\documentclass[11pt, reqno]{amsart}
\usepackage{preamble}
\usepackage{mathabx}
\usepackage{bm}

\title[Distinct partial sums in random orderings]{On the number of distinct partial sums in random orderings of finite abelian groups}
\author{Adrian Beker}
\address{Department of Mathematics, Stanford University, Stanford, CA 94305}
\email{abeker@stanford.edu}

\begin{document}

\begin{abstract}
    Let $G$ be a finite abelian group of order $N$, and let $x_1,\ldots,x_N$ be a uniformly random ordering of its elements. We show that the number of distinct partial sums 
    \[
        x_1,\ x_1+x_2,\ \ldots,\ x_1+x_2+\ldots+x_N
    \]
    is $(1-e^{-1} + o(1))N$ with high probability as $N \to \infty$. This confirms and strengthens a conjecture of Lev. The key ingredient in our approach is a joint asymptotic equidistribution result for sums of disjoint subsets of prescribed sizes, which may be of independent interest.
\end{abstract}

\maketitle

\section{Introduction}\label{sec:intro}

Let $G$ be a finite abelian group, written additively. For a subset $A \subseteq G$ and an ordering $\pi = (x_1,\ldots,x_{|A|})$ of $A$, define its set of partial sums to be
\[
    S(\pi) \vcentcolon= \Bigl\{\sum_{i=1}^{j}x_i : j \in \bigl[|A|\bigr]\Bigr\}.
\]
The study of the set $S(\pi)$, and in particular its size, plays an important role in additive combinatorics and related areas. For example, Graham's rearrangement conjecture states that when $G = \Z/p\Z$ and $p$ is prime, then any $A$ not containing zero admits an ordering $\pi$ such that $|S(\pi)| = |A|$, i.e.\ all partial sums are distinct. After a flurry of progress in recent years \cite{kravitz, bedert-kravitz, bedert-bucic-kravitz-montgomery-muyesser}, the last remaining case of this conjecture (for sufficiently large $p$) has been resolved by Pham and Sauermann \cite{pham-sauermann}.

A somewhat different motivation for studying $S(\pi)$ comes from an old question of Erdős and Graham \cite[p.\ 96]{erdos-graham} (see also \cite{bloom-erdosproblems-478}), which asks to determine the asymptotic behavior of $|S(\pi)|$ when $\pi = (1,2,\ldots,p-1)$ and $G$ is the multiplicative group $(\Z/p\Z)^{\times}$. Fixing a primitive root $g$ modulo $p$ and taking indices with respect to $g$, one can equivalently consider $\pi = (\mathrm{ind}_g1, \mathrm{ind}_g2, \ldots, \mathrm{ind}_g(p-1))$ and the additive group $G = \Z/(p-1)\Z$. Given the incompatibility of additive and multiplicative structure in the finite field $\F_p$, one may expect the indices of the elements $1,2,\ldots,p-1$ to behave somewhat like a random ordering of $\Z/(p-1)\Z$.

The above considerations led Lev \cite{lev} to investigate, among other questions, the typical behavior of $|S(\pi)|$. He proved \cite[Theorem 3]{lev} that if $G$ is any finite abelian group and $\bm{\pi}$ is a uniformly random ordering of $G$, then the expected value of $|S(\bm{\pi})|$ is at least $e^{-1}|G|$.\footnote{Here and throughout the paper, random variables are written using boldface text.} He went on to conjecture that in fact
\begin{equation}
    \label{eq:conj}
    \E\bigl[|S(\bm{\pi})|\bigr] = (1-e^{-1}+o(1))|G|.
\end{equation}
This conjecture is motivated by the analogy with the classical occupancy problem, where $N$ balls are thrown independently and uniformly at random into $N$ bins and one is interested in the number of non-empty bins. Very recently, Berend, Mamana and Robinson \cite{berend-mamana-robinson} improved Lev's bound to
\[
    \frac{1}{2}|G| + O(1) \leq \E\bigl[|S(\bm{\pi})|\bigr] \leq \frac{1+\log 2}{2}|G| + O(\log |G|),
\]
and reiterated the conjecture that \eqref{eq:conj} holds.

In this paper, we resolve Lev's conjecture in the following strong form.

\begin{theorem}
    \label{thm:main}
    Let $\bm{\pi}$ be a uniformly random ordering of $G$. Then as $|G| \to \infty$, we have
    \begin{equation}
        \label{eq:moments}
        \E\bigl[|S(\bm{\pi})|\bigr] = (1-e^{-1}+o(1))|G|, \quad \E\bigl[|S(\bm{\pi})|^2\bigr] = (1-e^{-1}+o(1))^2|G|^2.
    \end{equation}
    In particular, with high probability as $|G| \to \infty$, we have $|S(\bm{\pi})| = (1-e^{-1}+o(1))|G|$.
\end{theorem}

In other words, not only is $|S(\pi)|$ on average equal to $(1-e^{-1}+o(1))|G|$, but in fact asymptotically almost all orderings $\pi$ have this number of distinct partial sums.

The main ingredient in the proof of Theorem \ref{thm:main} is the following result, which may be of independent interest. It states that the sums in a random partition of $G$ into a fixed number of parts of prescribed sizes are asymptotically equidistributed, subject to the obvious necessary conditions. Here, the asymptotic is uniform over the sizes of the parts and the target values of the sums.

\begin{theorem}
    \label{thm:equidistribution}
    For any positive integer $r$, there exists a function $\varepsilon_r \colon \N \to (0,\infty)$ such that $\lim_{n\to\infty}\varepsilon_r(n) = 0$ and the following holds. Let $G$ be a finite abelian group and let $k_1,\ldots,k_r$ be positive integers such that $\sum_{j=1}^{r}k_j=|G|$. Write $\cP_{k_1,\ldots,k_r}(G)$ for the set of all ordered partitions $(S_1,\ldots,S_r)$ of $G$ such that $|S_j| = k_j$ for all $j \in [r]$. Let $\bm{(S_1,\ldots,S_r)}$ be drawn uniformly at random from $\cP_{k_1,\ldots,k_r}(G)$ and let $y_1,\ldots,y_r \in G$ be such that $\sum_{j=1}^{r}y_j = \sum_{x\in G}x$. Then
    \[
        \P\Bigl(\sum_{x\in \bm{S_j}}x = y_j \text{ for all } j \in [r]\Bigr) \leq \bigl(1+\varepsilon_r(|G|)\bigr)|G|^{-r+1}.
    \]
    Moreover, if $k_j \geq 3$ for all $j \in [r]$, then
    \[
        \P\Bigl(\sum_{x\in \bm{S_j}}x = y_j \text{ for all } j \in [r]\Bigr) \geq \bigl(1-\varepsilon_r(|G|)\bigr)|G|^{-r+1}.
    \]
\end{theorem}

\begin{remark}
    \label{rem:size_three}
    Some assumption on $k_1,\ldots,k_r$ is necessary for the lower bound in Theorem \ref{thm:equidistribution} to hold; e.g.\ if $r = 2$, $G = (\Z/2\Z)^n$ and $k_1 = 2$, then $\sum_{x\in\bm{S_1}}x \neq 0$ deterministically, and so the above probability is $0$ whenever $y_1 = 0$. This condition can be relaxed if we restrict to a class of groups having an asymptotically negligible proportion of $2$-torsion elements, e.g.\ cyclic groups. However, one should still retain the assumption that $k_j = 1$ for at most one $j$, as otherwise the probability is $0$ whenever the corresponding $j_1,j_2 \in [r]$ have $y_{j_1} = y_{j_2}$.
\end{remark}

We note that in the special case $r = 2$, equidistribution statements of this kind have recently been established independently by Pach \cite{pach} and Wang \cite{wang}.

The rest of the paper is organized as follows. In Section \ref{sec:equidistribution}, we prove Theorem \ref{thm:equidistribution} using a Fourier-analytic approach. In Section \ref{sec:main}, we give the deduction of Theorem \ref{thm:main}, which is based on an inclusion--exclusion argument.

\subsection{Concurrent work}

Lev's conjecture has very recently been resolved in independent and concurrent works of Brasoveanu \cite{brasoveanu} and Kong \cite{kong}, both of which disclose substantial use of AI. Furthermore, the results of Brasoveanu \cite[Theorems 1, 3]{brasoveanu} recover the asymptotic in probability for $|S(\bm{\pi})|$ from Theorem \ref{thm:main}, with sharper error terms. Closely related joint equidistribution estimates, corresponding to the regime of Theorem \ref{thm:equidistribution} in which all parts are sufficiently large, appear in \cite[Lemma 2]{brasoveanu} and \cite[Lemma 1]{kong}. The present work has been carried out independently of \cite{brasoveanu, kong}; its core ideas and arguments had been developed before \cite{brasoveanu, kong} appeared on arXiv.

\subsection{Notation}

Our notational conventions are largely standard. As usual, given a positive integer $n$, we abbreviate the set $\{1,\ldots,n\}$ to $[n]$. $G$ will always denote a finite abelian group, and we will use the shorthand notation $N \vcentcolon= |G|$ throughout. $G$ will be equipped with the uniform probability measure, and the dual group $\widehat{G}$ (the group of characters of $G$) will carry the counting measure. Given a function $f \colon G \to \C$, its Fourier transform is accordingly defined to be
\[
    \widehat{f} \colon \widehat{G} \to \C, \quad \gamma \mapsto \frac{1}{N}\sum_{x\in G}f(x)\overline{\gamma(x)}.
\]
Given a function $\phi \colon \widehat{G} \to \C$, its inverse Fourier transform is
\[
    \widecheck{\phi} \colon G \to \C, \quad x \mapsto \sum_{\gamma\in\widehat{G}}\phi(\gamma)\gamma(x).
\]

\section{Proof of Theorem \ref{thm:equidistribution}}\label{sec:equidistribution}

In this section, we prove Theorem \ref{thm:equidistribution}; we assume throughout that $N$ is large in terms of $r$. The main argument can be viewed as a variant of the Hardy--Littlewood circle method. The starting point is to note that, by orthogonality of characters,
\begin{equation}
    \label{eq:prob}
    \binom{N}{k_1,\ldots,k_r}\P\Bigl(\sum_{x\in \bm{S_j}}x = y_j \text{ for all } j \in [r]\Bigr) = \sum_{(S_1,\ldots,S_r)\in\cP_{k_1,\ldots,k_r}(G)}\prod_{j=1}^{r}\Biggl(\frac{1}{N}\sum_{\gamma\in\widehat{G}}\gamma\Bigl(\sum_{x\in S_j}x-y_j\Bigr)\Biggr).
\end{equation}
Expanding out the product and using the homomorphism property, the right-hand side becomes
\[
    \sum_{(S_1,\ldots,S_r)\in\cP_{k_1,\ldots,k_r}}\frac{1}{N^r}\sum_{\gamma_1,\ldots,\gamma_r\in\widehat{G}}\prod_{j=1}^{r}\Bigl(\gamma_j(-y_j)\prod_{x\in S_j}\gamma_j(x)\Bigr).
\]
By changing the order of summation, we may write this as
\begin{equation}
    \label{eq:sum_prod}
    \frac{1}{N^r}\sum_{\gamma_1,\ldots,\gamma_r\in\widehat{G}}\prod_{j=1}^{r}\gamma_j(-y_j)\sum_{(S_1,\ldots,S_r)\in\cP_{k_1,\ldots,k_r}(G)}\prod_{j=1}^{r}\prod_{x\in S_j}\gamma_j(x).
\end{equation}
We now recognize the inner sum as the coefficient of $Z_1^{k_1}\ldots Z_r^{k_r}$ in the polynomial
\[
    P_{\gamma_1,\ldots,\gamma_r}(Z_1,\ldots,Z_r) \vcentcolon= \prod_{x\in G}\sum_{j=1}^{r}\gamma_j(x)Z_j.
\]
To extract this coefficient, we use the multivariate version of Cauchy's integral formula:
\[
    [Z_1^{k_1}\ldots Z_r^{k_r}]P_{\gamma_1,\ldots,\gamma_r}(Z_1,\ldots,Z_r) = \frac{1}{(2\pi i)^r}\oint_{C_1}\ldots\oint_{C_r}\frac{P_{\gamma_1,\ldots,\gamma_r}(z_1,\ldots,z_r)}{z_1^{k_1+1}\ldots z_r^{k_r+1}}\,dz_1\ldots dz_r,
\]
where $C_1,\ldots,C_r$ are circles centred at $0$, of arbitrary radii $\rho_1,\ldots,\rho_r > 0$, to be specified later. Hence, putting everything together, we obtain that the left-hand side in \eqref{eq:prob} can be expressed as
\[
    \frac{1}{(2\pi i N)^r}\sum_{\gamma_1,\ldots,\gamma_r\in\widehat{G}}\prod_{j=1}^{r}\gamma_j(-y_j)\oint_{C_1}\ldots\oint_{C_r}\frac{\prod_{x\in G}\sum_{j=1}^{r}\gamma_j(x)z_j}{\prod_{j=1}^{r}z_j^{k_j+1}}\,dz_1\ldots\,dz_r.
\]
Parameterizing each $C_j$ in the usual way, we may rewrite this as
\begin{equation}
    \label{eq:sum_int}
    N^{-r}\prod_{j=1}^{r}\rho_j^{-k_j}\sum_{\gamma_1,\ldots,\gamma_r\in\widehat{G}}\prod_{j=1}^{r}\gamma_j(-y_j)\int_{[0,1]^r}e\Bigl(-\sum_{j=1}^{r}k_j\theta_j\Bigr)\prod_{x\in G}\sum_{j=1}^{r}\gamma_j(x)\rho_je(\theta_j)\,d\theta,
\end{equation}
where $e(t) \vcentcolon= e^{2\pi it}$ for $t \in \R$ and for $\theta \in [0,1]^r$ we write $\theta = (\theta_1,\ldots,\theta_r)$. If we now introduce for $\gamma = (\gamma_1,\ldots,\gamma_r)\in\widehat{G}^r$ and $\theta \in [0,1]^r$ the function
\[
    f_{\gamma,\theta} \colon \widehat{G} \to \C, \quad \chi \mapsto \sum_{j\in [r],\gamma_j=\chi}\rho_je(\theta_j),
\]
then we may write
\[
    \sum_{j=1}^{r}\gamma_j(x)\rho_je(\theta_j) = \sum_{\chi\in\widehat{G}}f_{\gamma,\theta}(\chi)\chi(x) = \widecheck{f_{\gamma,\theta}}(x).
\]
Hence, by the AM--GM inequality and Parseval's identity, we may upper bound the absolute value of the integrand in \eqref{eq:sum_int} by
\[
    \Bigl(\prod_{x\in G}|\widecheck{f_{\gamma,\theta}}(x)|^2\Bigr)^{\frac{1}{2}} \leq \Bigl(\frac{1}{N}\sum_{x\in G}|\widecheck{f_{\gamma,\theta}}(x)|^2\Bigr)^{\frac{N}{2}} = \lVert f_{\gamma,\theta}\rVert_2^N.
\]
Writing $p_{k_1,\ldots,k_r}^G(y_1,\ldots,y_r)$ for the probability on the left-hand side of \eqref{eq:prob} and making the choice $\rho_j = k_j/N$ for $j \in [r]$, it follows that
\begin{equation}
    \label{eq:normalized}
    N^{r-1}p_{k_1,\ldots,k_r}^G(y_1,\ldots,y_r) = \frac{\prod_{j=1}^{r}(N/k_j)^{k_j}}{N\binom{N}{k_1,\ldots,k_r}}\sum_{\gamma\in\widehat{G}^r}\prod_{j=1}^{r}\gamma_j(-y_j)\int_{[0,1]^r}e\Bigl(-\sum_{j=1}^{r}k_j\theta_j\Bigr)\prod_{x\in G}\widecheck{f_{\gamma,\theta}}(x)\,d\theta.
\end{equation}
We now let $L \vcentcolon= \{j\in [r] : k_j > 4r\log N\}$\footnote{We may assume $L$ is non-empty since for large $N$ we have $\max_{j\in[r]}k_j \geq N/r>4r\log N$.} and decompose $\widehat{G}^r$ into the set
\[
    \mathfrak{M} \vcentcolon= \{\gamma \in \widehat{G}^r : \gamma|_L \text{ is constant}\},
\]
which plays the role of the major arcs, and its complement $\mathfrak{m}$, which can correspondingly be thought of as the minor arcs. Then by the triangle inequality and the estimates $e(n/e)^n \leq n! \leq en(n/e)^n$, the total contribution of the minor arcs to the right-hand side of \eqref{eq:normalized} is at most
\begin{equation}
    \label{eq:minor_arcs}
    \frac{e^{r-1}}{N}\prod_{j=1}^{r}k_j\sum_{\gamma\in\mathfrak{m}}\int_{[0,1]^r}\lVert f_{\gamma,\theta}\rVert_2^N\,d\theta.
\end{equation}
By the triangle inequality, for $\chi\in\widehat{G}$ we have
\[
    |f_{\gamma,\theta}(\chi)| \leq \frac{1}{N}\sum_{j\in[r],\gamma_j=\chi}k_j,
\]
so in particular $\lVert f_{\gamma,\theta}\rVert_1 \leq 1$. Now if $\lVert f_{\gamma,\theta}\rVert_{\infty} \geq 1-\frac{4r\log N}{N}$, there must exist $\chi_0 \in \widehat{G}$ such that the sum of $k_j$ over all $j \in [r]$ with $\gamma_j = \chi_0$ is at least $N-4r\log N$. In particular, for any $j$ with $\gamma_j \neq \chi_0$ we must have $k_j \leq 4r \log N$, i.e.\ $j\not\in L$. In other words, $\gamma|_L$ is constant and equal to $\chi_0$. Therefore, we conclude that for any $\gamma \in \mathfrak{m}$ we have $\lVert f_{\gamma,\theta}\rVert_{\infty} < 1-\frac{4r\log N}{N}$ and hence
\[
    \lVert f_{\gamma,\theta}\rVert_2 \leq \lVert f_{\gamma,\theta}\rVert_1^{\frac{1}{2}}\lVert f_{\gamma,\theta}\rVert_{\infty}^{\frac{1}{2}} < 1-\frac{2r\log N}{N}.
\]
It thus follows that \eqref{eq:minor_arcs} is at most
\[
    e^{r-1}N^{r-1}|\mathfrak{m}|\Bigl(1-\frac{2r\log N}{N}\Bigr)^N \leq e^{r-1}N^{2r-1}\exp\Bigl(-\frac{2r\log N}{N}\cdot N\Bigr) = \frac{e^{r-1}}{N} = o(1).
\]

To deal with the major arcs, we observe that their contribution to the right-hand side of \eqref{eq:normalized} is exactly
\[
    N^{r-|L|}\P\Biggl(\sum_{x\in\bm{S_j}}x = y_j \text{ for all } j \in [r]\setminus L, \sum_{x\in\bigcup_{j\in L}\bm{S_j}}x = \sum_{j\in L}y_j\Biggr).
\]
Write $\ell \vcentcolon= |L|$ and assume without loss of generality that $k_1\leq\ldots\leq k_r$. To complete the proof of Theorem \ref{thm:equidistribution}, it suffices to show that, for some function $\wt{\varepsilon}_r \colon \N \to (0,\infty)$ tending to zero,
\begin{equation}
    \label{eq:upper_bound}
    \P\Bigl(\sum_{x\in\bm{S_j}}x=y_j \text{ for all } j \in [r-\ell]\Bigr) \leq \bigl(1+\wt{\varepsilon}_r(|G|)\bigr)|G|^{\ell-r}
\end{equation}
and also that if $k_j \geq 3$ for all $j \in [r-\ell]$, then
\begin{equation}
    \label{eq:lower_bound}
    \P\Bigl(\sum_{x\in\bm{S_j}}x=y_j \text{ for all } j \in [r-\ell]\Bigr) \geq \bigl(1-\wt{\varepsilon}_r(|G|)\bigr)|G|^{\ell-r}.
\end{equation}
To accomplish this, we use the following strategy. The $(r-\ell)$-tuple $\bm{(S_1,\ldots,S_{r-\ell})}$ can be sampled by starting from $G$ and successively removing uniformly random subsets of sizes $k_1,\ldots,k_{r-\ell}$ respectively. The crucial point is that, since the sets removed are so small, the underlying distribution of subset sums doesn't change significantly. Hence, we may appeal to the case $r = 2$ of the result, which guarantees equidistribution of sums of subsets taken over the whole of $G$.

To make the above ideas precise, write the probability appearing in \eqref{eq:upper_bound} and \eqref{eq:lower_bound} as
\begin{equation}
    \label{eq:cond_prod}
    \prod_{j=1}^{r-\ell}\P\Bigl(\sum_{x\in\bm{S_j}}x=y_j\ \Big|\ \sum_{x\in\bm{S_i}}x=y_i \text{ for all } i \in [j-1]\Bigr).
\end{equation}
Now fix an index $j \in [r-\ell]$. For any $(S_1,\ldots,S_{j-1},T) \in \cP_{k_1,\ldots,k_{j-1},\sum_{i=j}^{r}k_i}(G)$, conditional on the event that $\bm{S_i} = S_i$ for all $i \in [j-1]$, $\bm{S_j}$ is uniformly distributed on the $k_j$-subsets of $T$. This is the same distribution as that of $\bm{R_j}$ conditional on $\bm{R_j} \subseteq T$, where $\bm{R_j}$ is a uniformly random $k_j$-subset of $G$. Let $A_j$ and $B$ denote the events that $\sum_{x\in\bm{R_j}}x = y_j$ and $\bm{R_j} \subseteq T$ respectively. Then we have
\[
    \P(A_j \mid B) - \P(A_j) = \frac{\P(A_j)\P(B^c)-\P(A_j\cap B^c)}{\P(B)}.
\]
For any $x \in G$ we have $\P(x\in\bm{R_j}) = k_j/N$, and hence by the union bound,
\[
    \P(B^c) = \P(\bm{R_j}\cap T^c \neq \varnothing) \leq \sum_{x\in T^c}\P(x\in\bm{R_j}) = \frac{|T^c|k_j}{N} = \frac{k_j}{N}\sum_{i=1}^{j-1}k_i \leq \frac{16r^3(\log N)^2}{N}.
\]
In particular, if $N$ is large, $\P(B) \geq \frac{1}{2}$. On the other hand, by the case $r = 2$ of Theorem \ref{thm:equidistribution},
\[
    \P(A_j) \leq \frac{1+\varepsilon_2(N)}{N},
\]
which is certainly at most $2/N$ if $N$ is large enough. Therefore, we have
\[
    \P(A_j\mid B) \leq \frac{1+\varepsilon_2(N)}{N} + \frac{64r^3(\log N)^2}{N^2}
\]
and hence \eqref{eq:cond_prod} is at most
\[
    N^{\ell-r}\Bigl(1+\varepsilon_2(N)+\frac{64r^3(\log N)^2}{N}\Bigr)^r.
\]

In the other direction, if $k_j \geq 3$, then the case $r = 2$ of Theorem \ref{thm:equidistribution} gives the corresponding lower bound
\[
    \P(A_j) \geq \frac{1-\varepsilon_2(N)}{N}.
\]
Furthermore, the union bound implies that
\[
    \P(A_j \cap B^c) \leq \sum_{x\in T^c}\P\Bigl(\sum_{z\in\bm{R_j}}z=y_j,\ x\in\bm{R_j}\Bigr) = \frac{k_j}{N}\sum_{x\in T^c}\P\Bigl(\sum_{z\in\bm{R_j}\setminus\{x\}}z=y_j-x\ \Big|\ x\in\bm{R_j}\Bigr).
\]
Conditional on $x \in \bm{R_j}$, $\bm{R_j}\setminus\{x\}$ is a uniformly random $(k_j-1)$-subset of $G\setminus\{x\}$, which can be generated via sampling without replacement. On the event that its sum equals $y_j-x$, the first $k_j-2$ sampled elements uniquely determine the remaining one. Hence, the above conditional probability is at most $1/(N-k_j)$, and we obtain
\[
    \P(A_j\cap B^c) \leq \frac{k_j|T^c|}{N(N-k_j)} \leq \frac{32r^3(\log N)^2}{N^2}
\]
provided $N$ is large. It now follows that
\[
    \P(A_j\mid B) \geq \frac{1-\varepsilon_2(N)}{N}-\frac{64r^3(\log N)^2}{N^2}
\]
and hence \eqref{eq:cond_prod} is at least
\[
    N^{\ell-r}\Bigl(1-\varepsilon_2(N)-\frac{64r^3(\log N)^2}{N}\Bigr)^r.
\]
This completes the proof of \eqref{eq:upper_bound} and \eqref{eq:lower_bound}, conditional on the case $r = 2$ of Theorem \ref{thm:equidistribution}. It therefore remains to establish the result in this special case. Even though this can be deduced from the results of Wang \cite{wang}, we give a proof here. Our argument is different, and besides making the paper self-contained, it provides a more unified treatment from a methodological point of view.

So let $r = 2$, and assume without loss of generality that $k_1 \leq k_2$. We may also assume that $k_1 \geq 3$; the cases $k_1 = 1$ and $k_1 = 2$ can be verified directly. The key observation is that the polynomial $P_{\gamma_1,\gamma_2}$ admits a particularly simple explicit expression:
\begin{align*}
    P_{\gamma_1,\gamma_2}(Z_1,Z_2) &= \prod_{x\in G}\bigl(\gamma_1(x)Z_1+\gamma_2(x)Z_2\bigr)\\
    &= (-Z_2)^N\prod_{x\in G}\gamma_1(x)\prod_{x\in G}\bigl(-Z_1/Z_2-(\overline{\gamma_1}\gamma_2)(x)\bigr)\\
    &= \gamma_1\Bigl(\sum_{x\in G}x\Bigr)(-Z_2)^N\bigl((-Z_1/Z_2)^d-1\bigr)^{N/d}\\
    &= \gamma_1\Bigl(\sum_{x\in G}x\Bigr)\bigl(Z_1^d-(-Z_2)^d\bigr)^{N/d},
\end{align*}
where $d = |\operatorname{im}(\overline{\gamma_1}\gamma_2)|$. It now follows from \eqref{eq:sum_prod} and the binomial theorem that
\begin{align*}
    \binom{N}{k_1}p_{k_1,k_2}^G(y_1,y_2) &= \frac{1}{N^2}\sum_{\substack{\gamma_1,\gamma_2\in\widehat{G}\\|\operatorname{im}(\overline{\gamma_1}\gamma_2)| \mid k_1}}\gamma_1\Bigl(\sum_{x\in G}x-y_1\Bigr)\gamma_2(-y_2)(-1)^{k_2+k_2/|\operatorname{im}(\overline{\gamma_1}\gamma_2)|}\binom{N/|\operatorname{im}(\overline{\gamma_1}\gamma_2)|}{k_1/|\operatorname{im}(\overline{\gamma_1}\gamma_2)|}\\
    &= \frac{1}{N}\sum_{\substack{\gamma\in\widehat{G}\\|\operatorname{im}(\gamma)|\mid k_1}}\gamma(-y_2)(-1)^{k_2+k_2/|\operatorname{im}(\gamma)|}\binom{N/|\operatorname{im}(\gamma)|}{k_1/|\operatorname{im}(\gamma)|},
\end{align*}
where we made the change of variables $\gamma = \overline{\gamma_1}\gamma_2$ in the second equality. Hence, we have
\begin{equation}
    \label{eq:final_sum}
    \bigl|Np_{k_1,k_2}^G(y_1,y_2)-1\Bigr| \leq \sum_{\substack{\gamma\in\widehat{G}\setminus\{1\}\\|\operatorname{im}(\gamma)|\mid k_1}}\binom{N/|\operatorname{im}(\gamma)|}{k_1/|\operatorname{im}(\gamma)|}\Bigg/\binom{N}{k_1}.
\end{equation}
Writing $d = |\operatorname{im}(\gamma)|$ for $\gamma\in\widehat{G}\setminus\{1\}$ such that $|\operatorname{im}(\gamma)| \mid k_1$, the above summand can then be written as
\begin{equation}
    \label{eq:factorials}
    \frac{(N/d)!}{N!}\cdot\frac{k_1!}{(k_1/d)!}\cdot\frac{k_2!}{(k_2/d)!}.
\end{equation}
If $k_1 \leq k_2-2d$, replacing $(k_1,k_2)$ by $(k_1+d,k_2-d)$ changes the value of the above expression by a factor of
\[
    \prod_{j=1}^{d-1}\frac{k_1+j}{k_2-j} < 1.
\]
We thus see that, when $d \geq 3$, this quantity is largest when $(k_1,k_2) = (d,N-d)$; in this case, it equals
\[
    \frac{N/d}{\binom{N}{d}} \leq \Bigl(\frac{d}{N}\Bigr)^{d-1}.
\]
A simple application of calculus shows that, for $d$ in the range $[3, N/2]$, the latter quantity is maximized when $d = 3$, and equals $(3/N)^2 = O(1/N^2)$ in this case. On the other hand, for $d = 2$, \eqref{eq:factorials} is maximized when $(k_1,k_2) = (4,N-4)$, in which case it equals $\binom{N/2}{2}/\binom{N}{4} = O(1/N^2)$. In either case, we see that \eqref{eq:factorials} is at most $O(1/N^2)$, and hence the right-hand side in \eqref{eq:final_sum} is at most $N \cdot O(1/N^2) = O(1/N)$. We conclude that
\[
    p_{k_1,k_2}^G(y_1,y_2) = \frac{1}{N} + O(1/N^2),
\]
and so the proof is complete.

\begin{remark}
    \label{rem:emm}
    The argument combining the AM--GM inequality and Parseval's identity to bound the contribution of the minor arcs is closely related to the proof of \cite[Theorem 4.1]{eberhard-manners-mrazovic}. In fact, one could use the latter (or more precisely \cite[Theorem 2.4]{eberhard-additive-bijections}, the version for general finite abelian groups) as a black box to deduce an even stronger bound. The present argument is somewhat simpler, so we decided to include it in order to make the paper self-contained.
\end{remark}

\section{Proof of Theorem \ref{thm:main}}\label{sec:main}

The statements about the first and second moments of $|S(\bm{\pi})|$ imply that the variance of $|S(\bm{\pi})|$ is $o(|G|^2)$, whence the final statement of Theorem \ref{thm:main} follows by applying Chebyshev's inequality. It therefore suffices to prove the estimates \eqref{eq:moments}, which are in turn equivalent to
\[
    \E\bigl[|S(\bm{\pi})^c|\bigr] = (e^{-1}+o(1))|G|, \quad \E\bigl[|S(\bm{\pi})^c|^2\bigr] = (e^{-2}+o(1))|G|^2.
\]

Let $\bm{p_j} \vcentcolon= \sum_{i=1}^{j}\bm{x_i}$ for $j \in [N]$ denote the $j$-th partial sum, so that $S(\bm{\pi}) = \{\bm{p_j} : j \in [N]\}$. For $s \in G$ let $E_s$ be the event that $s \not\in S(\bm{\pi})$. Writing $s_0 \vcentcolon= \sum_{x\in G}x$, we have
\begin{equation}
    \label{eq:indicators}
    |S(\bm{\pi})^c| = \sum_{s\in G\setminus\{s_0\}}1_{E_s}.
\end{equation}
To calculate $\P(E_s)$, we use the inclusion--exclusion principle, or more precisely Bonferroni's inequalities. Given any $\delta \in (0,1)$, first choose an even positive integer $R$ such that 
\[
    \max_{K\in\{R-1,R\}}\Bigl|\sum_{r=0}^{K}\frac{(-1)^r}{r!}-\frac{1}{e}\Bigr| \leq e\delta.
\]
Then choose $N$ large enough so that $\varepsilon_r(N) \leq \delta$ for all $r \in [R+1]$. Then for $s \neq s_0$, we have
\[
    \sum_{\substack{J \subseteq [N-1]\\|J|\leq R-1}}(-1)^{|J|}\P\bigl(\bm{p_j} = s \text{ for all }j \in J\bigr)\leq \P(E_s) \leq \sum_{\substack{J \subseteq [N-1]\\|J|\leq R}}(-1)^{|J|}\P\bigl(\bm{p_j} = s \text{ for all }j \in J\bigr).
\]
To estimate the above summand, assume that $J$ is non-empty and enumerate it as an increasing sequence $j_1 < \ldots < j_r$. Then we have
\[
    \P\bigl(\bm{p_j} = s \text{ for all }j \in J\bigr) = \P\Bigl(\sum_{i=1}^{j_1}\bm{x_i} = s, \sum_{i=j_{\ell}+1}^{j_{\ell+1}}\bm{x_i} = 0 \text{ for all } \ell \in [r-1], \sum_{i=j_r+1}^{N}\bm{x_i} = s_0-s\Bigr).
\]
By Theorem \ref{thm:equidistribution}, the latter is at most $(1+\delta)N^{-r}$, and is at least $(1-\delta)N^{-r}$ if $J$ is \emph{good}, meaning that $j_1 \geq 3$, $j_{\ell+1}-j_{\ell} \geq 3$ for all $\ell\in[r-1]$ and $j_r \leq N-3$.
We therefore have
\begin{align*}
    \P(E_s) &\leq \sum_{\substack{J \subseteq [N-1]\\J \text{ good},\ |J| \leq R}}(-1)^{|J|}\bigl(1+(-1)^{|J|}\delta\bigr)N^{-|J|} + \sum_{\substack{J \subseteq [N-1]\\J \text{ not good},\ |J| \leq R}}(1+\delta)N^{-|J|}\\
    &\leq \sum_{\substack{J \subseteq [N-1]\\|J| \leq R}}(-1)^{|J|}N^{-|J|} + \delta\sum_{\substack{J \subseteq [N-1]\\|J| \leq R}}N^{-|J|} + \sum_{\substack{J \subseteq [N-1]\\J \text{ not good},\ |J| \leq R}}(2+\delta)N^{-|J|}.
\end{align*}
The number of $r$-subsets of $[N-1]$ that are not good is at most $2(r+1)N^{r-1}$ and hence
\begin{align*}
    \P(E_s) &\leq \sum_{r=0}^{R}\binom{N-1}{r}(-1/N)^r + \delta\sum_{r=0}^{R}\binom{N-1}{r}N^{-r} + 3\sum_{r=0}^{R}2(r+1)N^{r-1}\cdot N^{-r}\\
    &\leq \sum_{r=0}^{R}\frac{(-1)^r}{r!}\prod_{\ell=1}^{r}\Bigl(1-\frac{\ell}{N}\Bigr) + \delta\sum_{r=0}^{R}\frac{1}{r!} + \frac{3(R+1)(R+2)}{N}.
\end{align*}
The middle term is at most $e\delta$. As $N \to \infty$, the other two terms converge to $\sum_{r=0}^{R}(-1)^r/r!$ and $0$ respectively. Thus, by choosing $N$ sufficiently large, one can ensure that these terms are at most $1/e+2e\delta$ and $e\delta$ respectively. Hence, for large enough $N$, we have
\[
    \P(E_s) \leq \frac{1}{e}+4e\delta
\]
for all $s \in G\setminus\{s_0\}$. The lower bound is entirely analogous. 
By a similar argument as above, we obtain that if $N$ is chosen sufficiently large, then
\[
    \P(E_s) \geq \frac{1}{e}-4e\delta
\]
for all $s \in G\setminus\{s_0\}$. Thus, for all large enough $N$, it follows from \eqref{eq:indicators} and linearity of expectation that
\[
    (N-1)\Bigl(\frac{1}{e}-4e\delta\Bigr) \leq \E\bigl[|S(\bm{\pi})^c|\bigr] \leq (N-1)\Bigl(\frac{1}{e}+4e\delta\Bigr).
\]
Since $\delta > 0$ can be made arbitrarily small, the desired first-moment estimate follows.

The proof of the second-moment estimate is similar. With $\delta$ and $R$ as before, except that now $R$ is chosen so as to satisfy
\[
    \max_{K\in\{R-1,R\}}\Bigl|\sum_{r=0}^{K}\frac{(-2)^r}{r!}-\frac{1}{e^2}\Bigr| \leq e^2\delta,
\]
for distinct $s_1,s_2 \neq s_0$ we have
\[
    \sum_{\substack{J \subseteq [N-1]\\|J|\leq R-1}}(-1)^{|J|}\P\bigl(\forall j \in J\ \bm{p_j} \in \{s_1,s_2\}\bigr)\leq \P(E_{s_1} \cap E_{s_2}) \leq \sum_{\substack{J \subseteq [N-1]\\|J|\leq R}}(-1)^{|J|}\P\bigl(\forall j \in J\ \bm{p_j} \in \{s_1,s_2\}\bigr).
\]
The probability appearing in the above summand can be expressed as
\[
     \sum_{z\in\{s_1,s_2\}^r}\P\Bigl(\sum_{i=1}^{j_1}\bm{x_i} = z_1, \sum_{i=j_{\ell}+1}^{j_{\ell+1}}\bm{x_i} = z_{\ell+1}-z_{\ell} \text{ for all } \ell \in [r-1], \sum_{i=j_r+1}^{N}\bm{x_i} = s_0-z_r\Bigr).
\]
Again by Theorem \ref{thm:equidistribution}, this quantity is always at most $(1+\delta)2^rN^{-r}$, and is at least $(1-\delta)2^rN^{-r}$ whenever $J$ is good. We thus obtain
\begin{align*}
    \P(E_{s_1}\cap E_{s_2}) &\leq \sum_{\substack{J \subseteq [N-1]\\J \text{ good},\ |J| \leq R}}(-1)^{|J|}\cdot2^{|J|}\bigl(1+(-1)^{|J|}\delta\bigr)N^{-|J|} + \sum_{\substack{J \subseteq [N-1]\\J \text{ not good},\ |J| \leq R}}(1+\delta)2^{|J|}N^{-|J|}\\
    &\leq \sum_{\substack{J \subseteq [N-1]\\|J| \leq R}}(-2)^{|J|}N^{-|J|} + \delta\sum_{\substack{J \subseteq [N-1]\\|J| \leq R}}2^{|J|}N^{-|J|} + \sum_{\substack{J \subseteq [N-1]\\J \text{ not good},\ |J| \leq R}}(2+\delta)2^{|J|}N^{-|J|}.
\end{align*}
Using the upper bound on the number of subsets of a given size that are not good, similarly as before we obtain
\begin{align*}
    \P(E_{s_1}\cap E_{s_2}) &\leq \sum_{r=0}^{R}\binom{N-1}{r}(-2/N)^r + \delta\sum_{r=0}^{R}\binom{N-1}{r}(2/N)^r + 3\sum_{r=0}^{R}2(r+1)N^{r-1}\cdot (2/N)^r\\
    &\leq \sum_{r=0}^{R}\frac{(-2)^r}{r!}\prod_{\ell=1}^{r}\Bigl(1-\frac{\ell}{N}\Bigr) + \delta\sum_{r=0}^{R}\frac{2^r}{r!} + \frac{3(R+1)2^{R+3}}{N}.
\end{align*}
The second term is now at most $e^2\delta$, whereas the other two terms converge to $\sum_{r=0}^{R}(-2)^r/r!$ and $0$ as $N \to \infty$, respectively. Thus, by choosing $N$ large enough, we may ensure that
\[
    \P(E_{s_1}\cap E_{s_2}) \leq \frac{1}{e^2} + 4e^2\delta.
\]
The lower bound again follows similarly to the upper bound. In conclusion, we obtain that, for $N$ large enough in terms of $\delta$, for all distinct $s_1,s_2 \in G\setminus\{s_0\}$ we have
\[
    \frac{1}{e^2} - 4e^2\delta \leq \P(E_{s_1}\cap E_{s_2}) \leq \frac{1}{e^2} + 4e^2\delta.
\]
The desired estimate now follows by squaring \eqref{eq:indicators} and applying linearity of expectation. Thus, the proof of Theorem \ref{thm:main} is complete.

\section{AI statement}\label{sec:ai_statement}

The overall approach to the proof of Theorem \ref{thm:main}, consisting of using the inclusion--exclusion principle to reduce to an equidistribution statement such as Theorem \ref{thm:equidistribution}, is due to the author. In the course of proving Theorem \ref{thm:equidistribution}, the author has benefited from discussions with GPT-6.2 Sol. In particular, Sol suggested the formulation of the Fourier-analytic approach in terms of the multivariate Cauchy integral formula. It also helped in identifying the correct statement of Theorem \ref{thm:equidistribution} and pointed out the need to handle parts of small size separately. Finally, the same tool was used for proofreading and literature search. The text of this paper is entirely human-written and the author takes full responsibility for it.

\bibliographystyle{amsplain}
\bibliography{references}

@misc {berend-mamana-robinson,
    AUTHOR = {Berend, D. and Mamana, S. and Robinson, T. J.},
    TITLE = {Random {S}ums in {F}inite {A}belian {G}roups},
    NOTE = {arXiv:2612.22191v1},
}

@misc {bloom-erdosproblems-478,
    AUTHOR = {Bloom, T. F.},
    TITLE = {{E}rdős {P}roblem \#478},
    NOTE = {\url{https://www.erdosproblems.com/478}. Accessed 12-24-2026},
  language = {english},
}

@book {erdos-graham,
    AUTHOR = {Erd\H{o}s, P. and Graham, R. L.},
     TITLE = {Old and new problems and results in combinatorial number
              theory},
    SERIES = {Monographies de L'Enseignement Math\'ematique [Monographs of
              L'Enseignement Math\'ematique]},
    VOLUME = {28},
 PUBLISHER = {Universit\'e{} de Gen\`eve, L'Enseignement Math\'ematique,
              Geneva},
      YEAR = {1980},
     PAGES = {128},
   MRCLASS = {10-02 (05-02)},
  MRNUMBER = {592420},
MRREVIEWER = {L.\ C.\ Eggan},
  language = {english},
}

@misc {kong,
    AUTHOR = {Kong, Weiming},
    TITLE = {On {L}ev's conjecture on random partial sums in finite abelian groups},
    NOTE = {arXiv:2612.33544v1},
}

@article {lev,
    AUTHOR = {Lev, Vsevolod F.},
     TITLE = {Permutations in abelian groups and the sequence {$n!\pmod p$}},
   JOURNAL = {European J. Combin.},
  FJOURNAL = {European Journal of Combinatorics},
    VOLUME = {27},
      YEAR = {2006},
    NUMBER = {5},
     PAGES = {635--643},
      ISSN = {0195-6698,1095-9971},
   MRCLASS = {11B50 (05A05)},
  MRNUMBER = {2215423},
MRREVIEWER = {Javier\ Cilleruelo},
       DOI = {10.1016/j.ejc.2005.03.003},
       URL = {https://doi-org.ezproxy.nsk.hr/10.1016/j.ejc.2005.03.003},
}

@misc {pham-sauermann,
    AUTHOR = {Pham, Huy Tuan and Sauermann, Lisa},
    TITLE = {On {G}raham's rearrangement conjecture},
    NOTE = {arXiv:2602.15797},
}

@misc {bedert-bucic-kravitz-montgomery-muyesser,
    AUTHOR = {Bedert, Benjamin and Bucić, Matija and Kravitz, Noah and Montgomery, Richard and Müyesser, Alp},
    TITLE = {On {G}raham's rearrangement conjecture over $\mathbb{F}_2^n$},
    NOTE = {arXiv:2508.18254v1},
}

@article {bedert-kravitz,
    AUTHOR = {Bedert, Benjamin and Kravitz, Noah},
     TITLE = {Graham's rearrangement conjecture beyond the rectification
              barrier},
   JOURNAL = {Israel J. Math.},
  FJOURNAL = {Israel Journal of Mathematics},
    VOLUME = {273},
      YEAR = {2026},
    NUMBER = {1},
     PAGES = {471--500},
      ISSN = {0021-2172,1565-8511},
   MRCLASS = {11B50 (05A15 11B13)},
  MRNUMBER = {5014110},
       DOI = {10.1007/s11856-025-2871-6},
       URL = {https://doi-org.ezproxy.nsk.hr/10.1007/s11856-025-2871-6},
}

@misc {brasoveanu,
    AUTHOR = {Brasoveanu, Andrei},
    TITLE = {Distinct partial sums of a random ordering of a finite abelian group: a proof of {L}ev's conjecture},
    NOTE = {arXiv:2612.33393v1},
}

@misc {pach,
    AUTHOR = {Pach, Péter Pál},
    TITLE = {Equidistribution of subset sums},
    NOTE = {arXiv:2505.12496},
    language = {english},
}

@article {wang,
    AUTHOR = {Wang, Jing},
     TITLE = {The asymptotic uniform distribution of subset sums},
   JOURNAL = {European J. Combin.},
  FJOURNAL = {European Journal of Combinatorics},
    VOLUME = {131},
      YEAR = {2026},
     PAGES = {Paper No. 104239, 7},
      ISSN = {0195-6698,1095-9971},
   MRCLASS = {11B13 (11K31)},
  MRNUMBER = {4955529},
       DOI = {10.1016/j.ejc.2025.104239},
       URL = {https://doi.org/10.1016/j.ejc.2025.104239},
       language = {english},
}

@misc {eberhard-additive-bijections,
    AUTHOR = {Eberhard, Sean},
    TITLE = {More on additive triples of bijections},
    NOTE = {arXiv:1704.02407v1},
}

@article {eberhard-manners-mrazovic,
    AUTHOR = {Eberhard, Sean and Manners, Freddie and Mrazovi\'c, Rudi},
     TITLE = {Additive triples of bijections, or the toroidal semiqueens
              problem},
   JOURNAL = {J. Eur. Math. Soc. (JEMS)},
  FJOURNAL = {Journal of the European Mathematical Society (JEMS)},
    VOLUME = {21},
      YEAR = {2019},
    NUMBER = {2},
     PAGES = {441--463},
      ISSN = {1435-9855,1435-9863},
   MRCLASS = {05A19 (11P55)},
  MRNUMBER = {3896207},
MRREVIEWER = {Lilu\ Zhao},
       DOI = {10.4171/JEMS/841},
       URL = {https://doi.org/10.4171/JEMS/841},
}

@article {kravitz,
    AUTHOR = {Kravitz, Noah},
     TITLE = {Rearranging small sets for distinct partial sums},
   JOURNAL = {Integers},
  FJOURNAL = {Integers. Electronic Journal of Combinatorial Number Theory},
    VOLUME = {24},
      YEAR = {2024},
     PAGES = {Paper No. A113, 5},
      ISSN = {1553-1732},
   MRCLASS = {11B50},
  MRNUMBER = {4843285},
MRREVIEWER = {Lixia\ Dai},
       DOI = {10.5281/zenodo.14547951},
       URL = {https://doi-org.ezproxy.nsk.hr/10.5281/zenodo.14547951},
}

\end{document}